\documentclass[reqno]{amsart}

\usepackage[T1]{fontenc}
\usepackage{lmodern}
\usepackage[a4paper,margin=2.7cm]{geometry}
\usepackage{microtype}
\usepackage{amssymb}
\usepackage[hidelinks]{hyperref}
\hypersetup{
  pdftitle={Counting sub-skew braces of prime power order},
  pdfauthor={Marco Damele},
  pdfkeywords={skew brace, left ideal, Sylow theorems, Frobenius' theorem}
}

\newtheorem{theorem}{Theorem}

\newtheorem{corollary}[theorem]{Corollary}

\numberwithin{equation}{section}

\DeclareMathOperator{\Aut}{Aut}
\DeclareMathOperator{\Sub}{Sub}
\newcommand{\cF}{\mathcal{F}}
\newcommand{\cO}{\mathcal{O}}
\newcommand{\arxiv}[1]{\href{https://arxiv.org/abs/#1}{\mbox{arXiv:\texttt{#1}}}}
\newcommand{\doi}[1]{\href{https://doi.org/#1}{doi:\nolinkurl{#1}}}

\begin{document}

\title{Counting sub-skew braces of prime power order}

\author{Marco Damele}
\address{Department of Mathematics and Computer Science, University of
  Cagliari, Via Ospedale 72, 09124 Cagliari, Italy}
\email{marco.damele@unica.it}



\begin{abstract}
We prove that if $p^r$ is a prime power dividing the order of a finite skew
brace, then the number of its sub-skew braces of order $p^r$ containing a given
left ideal of order $p^s$, with $s\le r$, is congruent to $1$ modulo $p$. This
analogue of a theorem of Frobenius follows from a more general congruence, valid
also for infinite skew braces.
\end{abstract}

\maketitle

\section{Introduction}

Let $G$ be a finite group, let $p$ be a prime and let $r\ge 0$ be an integer
such that $p^r$ divides $|G|$. A theorem of Frobenius~\cite{Frobenius} states
that
\[
  \#\{H\le G\mid |H|=p^r\}\equiv 1\pmod p.
\]
We prove the same congruence for the sub-skew braces of a finite skew brace.
It follows from a more general result (Theorem~\ref{thm:A}) on finite sets of
additive subgroups of order $p^r$, in which the skew brace may be infinite.
The proof is inspired by Wielandt's proof of Sylow's
theorem~\cite{Wielandt}.

Recall that a \emph{skew brace} is a triple $(B,+,\circ)$, where $(B,+)$ and
$(B,\circ)$ are groups, not necessarily abelian, such that
\[
  a\circ(b+c)=a\circ b-a+a\circ c\qquad\text{for all }a,b,c\in B.
\]
As usual, we write $B$ for the skew brace $(B,+,\circ)$. Guarnieri and
Vendramin~\cite{GuarnieriVendramin} introduced skew braces as a generalisation
of Rump's braces~\cite{Rump} in the study of set-theoretic solutions of the
Yang--Baxter equation. We recall some basic facts, for which we refer
to~\cite[Section~1]{GuarnieriVendramin} and~\cite[Section~1]{CSV}. The groups
$(B,+)$ and $(B,\circ)$ have the same identity, denoted by $0$, and the map
\[
  \lambda\colon(B,\circ)\longrightarrow\Aut(B,+),\qquad
  a\longmapsto\lambda_a,\qquad
  \lambda_a(b)=-a+a\circ b
\]
is a group homomorphism. A \emph{sub-skew brace} of $B$ is a subset of $B$ that
is a subgroup of both $(B,+)$ and $(B,\circ)$. A \emph{left ideal} of $B$ is a
subgroup $I$ of $(B,+)$ such that $\lambda_b(I)=I$ for every $b\in B$. Every
left ideal of $B$ is a sub-skew brace of $B$.

Let $B$ be a finite skew brace of order $p^nm$, where $p$ is a prime,
$n\ge 0$ and $m\ge 1$ are integers, and $p\nmid m$. A sub-skew brace of order
$p^n$ is called a \emph{Sylow $p$-sub-skew brace}. After earlier results for
special classes~\cite{CDDFT}, Truman~\cite{Truman} proved the existence of
Sylow $p$-sub-skew braces in full generality. An alternative proof using
trifactorised groups appears in~\cite{BPP}. Ferrara and
Trombetti~\cite{FerraraTrombetti} proved that every left ideal of $p$-power
order lies in a Sylow $p$-sub-skew brace and that the number of Sylow
$p$-sub-skew braces is congruent to $1$ modulo $p$. Our result extends this
last congruence to sub-skew braces of any order $p^r$ dividing $|B|$, and to
those containing a given left ideal of $p$-power order.

Now let $B$ be any skew brace, possibly infinite, let $p$ be a prime and let
$r\ge 0$ be an integer. We set
\[
  \Sub_{p^r}(B,+)=\{M\le(B,+)\mid |M|=p^r\}.
\]
A subset $\cF\subseteq\Sub_{p^r}(B,+)$ is \emph{$\lambda$-invariant} if
\[
  \lambda_b(M)\in\cF\qquad\text{for all }b\in B\text{ and }M\in\cF.
\]

\begin{theorem}\label{thm:A}
Let $B$ be a skew brace, $p$ a prime and $r\ge 0$ an integer. If
$\cF\subseteq\Sub_{p^r}(B,+)$ is finite and $\lambda$-invariant, then
\[
  \#\{H\in\cF\mid H\text{ is a sub-skew brace of }B\}\equiv|\cF|\pmod p.
\]
\end{theorem}

We write $H\le B$ if $H$ is a sub-skew brace of $B$.

\begin{corollary}[Relative Frobenius congruence]\label{cor:Frobenius}
Let $B$ be a finite skew brace, $p$ a prime and $r\ge 0$ an integer such that
$p^r$ divides $|B|$. If $I$ is a left ideal of $B$ of order $p^s$ with
$s\le r$, then
\[
  \#\{H\le B\mid I\subseteq H,\ |H|=p^r\}\equiv 1\pmod p.
\]
\end{corollary}

For $I=\{0\}$, this says that the number of sub-skew braces of $B$ of order
$p^r$ is congruent to $1$ modulo $p$.

\begin{corollary}[Sylow-type theorems]\label{cor:Sylow}
Let $B$ be a finite skew brace of order $p^nm$, where $p$ is a prime,
$n\ge 0$ and $m\ge 1$ are integers, and $p\nmid m$.
\begin{enumerate}
\item For every $0\le r\le n$, $B$ has a sub-skew brace of order $p^r$. In
  particular, $B$ has a Sylow $p$-sub-skew brace.
\item Every left ideal of $B$ of $p$-power order is contained in a Sylow
  $p$-sub-skew brace of $B$.
\item The number $n_p(B)$ of Sylow $p$-sub-skew braces of $B$ satisfies
  $n_p(B)\equiv 1\pmod p$.
\end{enumerate}
\end{corollary}

Part~(1) of Corollary~\ref{cor:Sylow} is due to Truman~\cite[Theorem~2.1 and
Corollary~2.2]{Truman}, and parts~(2) and~(3) are due to Ferrara and
Trombetti~\cite[Theorems~2.5 and~2.8]{FerraraTrombetti}.

\section{Proofs}

\begin{proof}[Proof of Theorem~\ref{thm:A}]
We first describe $|\cF|$ modulo $p$. Let $\mathcal{P}(B)$ be the set of subsets
of $B$, and consider the action of $(B,\circ)$ on $\mathcal{P}(B)$ given by
\[
  (B,\circ)\times\mathcal{P}(B)\longrightarrow\mathcal{P}(B),\qquad
  (b,X)\longmapsto b\circ X=\{b\circ x\mid x\in X\}.
\]
The set $\mathcal{P}(B)$ is the disjoint union of the orbits of the action, say
\[
  \mathcal{P}(B)=\bigsqcup_{t\in T}\cO_t
\]
for some index set $T$. Write $\cF=\{M_1,\dots,M_h\}$, where $h=|\cF|$. Each
$M_j$ lies in exactly one orbit, and so at most $h$ orbits meet $\cF$. Denote
them by $\cO_1,\dots,\cO_k$, where $k\le h$. Intersecting with $\cF$, we obtain
\[
  \cF=\bigsqcup_{t\in T}(\cO_t\cap\cF)=\bigsqcup_{i=1}^{k}(\cO_i\cap\cF),
\]
since $\cO_t\cap\cF=\emptyset$ for all the other orbits. Therefore
\[
  |\cF|=\sum_{i=1}^{k}|\cO_i\cap\cF|.
\]
Suppose for a moment that each $|\cO_i\cap\cF|$ is a power of $p$. Then each
summand is either equal to $1$ or divisible by $p$. Reducing the sum modulo $p$,
we obtain
\begin{equation}\label{eq:orbits}
  |\cF|\equiv\#\{i\mid|\cO_i\cap\cF|=1\}\pmod p.
\end{equation}
The theorem then follows, because the right-hand side of~\eqref{eq:orbits} is
the number of sub-skew braces in $\cF$. To see this, consider the sets
\[
  \mathcal{S}=\{H\in\cF\mid H\text{ is a sub-skew brace of }B\},\qquad
  \mathcal{I}=\{i\mid|\cO_i\cap\cF|=1\}.
\]
We show that the map
\[
  \Phi\colon\mathcal{S}\longrightarrow\mathcal{I},\qquad
  H\longmapsto i,\quad\text{where }H\in\cO_i,
\]
is a bijection. We first observe that, for all $M\in\cF$ and $b\in B$,
\begin{equation}\label{eq:key}
  b\circ M\in\cF\iff\bar b\in M,
\end{equation}
where $\bar b$ is the inverse of $b$ in $(B,\circ)$. To prove this, set
$N=\lambda_b(M)$. Since $\cF$ is $\lambda$-invariant, we have $N\in\cF$, and in
particular $N$ is a subgroup of $(B,+)$. Moreover, $b\circ x=b+\lambda_b(x)$ for
every $x\in B$, and so
\[
  b\circ M=\{b+\lambda_b(x)\mid x\in M\}=b+N.
\]
We claim that
\[
  b\circ M\in\cF\iff 0\in b\circ M\iff\bar b\in M.
\]
For the first equivalence, if $b\circ M\in\cF$, then $b\circ M$ is a subgroup of
$(B,+)$, and hence it contains $0$. Conversely, suppose that $0\in b\circ M=b+N$.
Then $0=b+y$ for some $y\in N$, and so $b=-y\in N$. Hence
$b\circ M=b+N=N\in\cF$.

For the second equivalence, $0\in b\circ M$ if and only if $b\circ x=0$ for some
$x\in M$. Since $0$ is the identity of $(B,\circ)$, the equality $b\circ x=0$
holds if and only if $x=\bar b$. Hence $0\in b\circ M$ if and only if
$\bar b\in M$.

\emph{$\Phi$ is well defined.} Let $H\in\mathcal{S}$ with $H\in\cO_i$. We show
that $i\in\mathcal{I}$ by proving that $\cO_i\cap\cF=\{H\}$. Clearly
$H\in\cO_i\cap\cF$. Conversely, every element of $\cO_i\cap\cF$ is of the form
$b\circ H$ for some $b\in B$ with $b\circ H\in\cF$. Then $\bar b\in H$
by~\eqref{eq:key}. Since $H$ is a subgroup of $(B,\circ)$, we have $b\in H$, and
so $b\circ H=H$. Hence $\cO_i\cap\cF=\{H\}$, that is, $|\cO_i\cap\cF|=1$ and
$i\in\mathcal{I}$.

\emph{$\Phi$ is injective.} If $\Phi(H)=\Phi(K)=i$, then $H$ and $K$ both belong
to $\cO_i\cap\cF$, which has only one element. Hence $H=K$.

\emph{$\Phi$ is surjective.} Let $i\in\mathcal{I}$ and write
$\cO_i\cap\cF=\{M\}$. Let $S_M$ be the stabiliser of $M$. If $b\in M$, then
$\bar b\circ M\in\cF$ by~\eqref{eq:key}, so $\bar b\circ M=M$ and $b\in S_M$.
Conversely, if $b\in S_M$, then $b=b\circ 0\in b\circ M=M$. Thus $M=S_M$ is a
subgroup of $(B,\circ)$. Hence $M\in\mathcal{S}$ and $\Phi(M)=i$.

It remains to prove that $|\cO_i\cap\cF|$ is a power of $p$ for every
$i=1,\dots,k$. Fix $i$ and choose $M\in\cO_i\cap\cF$, so that $\cO_i$ is the
orbit of $M$. Let $S_M$ be the stabiliser of $M$, and set
\[
  X=\{b\in B\mid b\circ M\in\cF\}.
\]
We compute $|X|$ in two ways. By~\eqref{eq:key}, we have
$X=\{b\in B\mid\bar b\in M\}$. Hence the map $X\to M$, $b\mapsto\bar b$, is a
bijection, and so $|X|=|M|=p^r$.

On the other hand, consider the map
\[
  \pi\colon X\longrightarrow\cO_i\cap\cF,\qquad b\longmapsto b\circ M.
\]
It is well defined by the definition of $X$. It is surjective, because every
element of $\cO_i\cap\cF$ is of the form $b\circ M$ for some $b\in B$ with
$b\circ M\in\cF$, that is, with $b\in X$. We now describe its fibres. Let
$b\in X$. For every $c\in B$, we have
\[
  c\circ M=b\circ M\iff(\bar b\circ c)\circ M=M\iff\bar b\circ c\in S_M
  \iff c\in b\circ S_M.
\]
Every such $c$ belongs to $X$, since $c\circ M=b\circ M\in\cF$. Hence
\[
  \pi^{-1}(b\circ M)=b\circ S_M,
\]
which has $|S_M|$ elements. Thus $X$ is the disjoint union of
$|\cO_i\cap\cF|$ fibres, each of size $|S_M|$, and therefore
\[
  p^r=|X|=|S_M|\,|\cO_i\cap\cF|.
\]
In particular, $|\cO_i\cap\cF|$ divides $p^r$, and so it is a power of $p$.
\end{proof}

\begin{proof}[Proof of Corollary~\ref{cor:Frobenius}]
Let
\[
  \cF=\{M\in\Sub_{p^r}(B,+)\mid I\subseteq M\}.
\]
Since $\lambda_b(I)=I$ for every $b\in B$, the set $\cF$ is
$\lambda$-invariant. By Spiegel~\cite[Theorem~3]{Spiegel}, we have
$|\cF|\equiv 1\pmod p$ (see also~\cite{Weisner} for $p$-groups). The result
follows from Theorem~\ref{thm:A}.
\end{proof}

\begin{proof}[Proof of Corollary~\ref{cor:Sylow}]
By Corollary~\ref{cor:Frobenius} with $I=\{0\}$, the number of sub-skew braces
of $B$ of order $p^r$ is congruent to $1$ modulo $p$ for every $0\le r\le n$.
In particular it is nonzero, which proves~(1), and the case $r=n$ is~(3). If
$I$ is a left ideal of $B$ of $p$-power order, then
Corollary~\ref{cor:Frobenius} with $r=n$ gives~(2).
\end{proof}

The left ideal hypothesis in Corollaries~\ref{cor:Frobenius}
and~\ref{cor:Sylow}(2) is essential. A sub-skew brace of $p$-power order need not
lie in a Sylow $p$-sub-skew brace, see~\cite[Example~1]{Damele}
and~\cite[Example~2.4]{FerraraTrombetti}, although it does when $B$ is left
nilpotent~\cite[Theorem~A(c)]{EGGK}.

\subsection*{Use of AI tools}
The author used ChatGPT (OpenAI) and Claude (Anthropic) to develop the proof of
Theorem~\ref{thm:A}, to write out its details, and to draft, review and revise the text.
Claude was also used to typeset the paper, to check the bibliography, and to
test the congruences by computer on skew braces of small order. The author has
checked all the arguments and references and takes full responsibility for the
content of the paper.

\end{document}